\documentclass[pdflatex,sn-mathphys-num]{sn-jnl}

\usepackage{amsmath,amssymb,amsfonts}
\usepackage{amsthm}
\usepackage{xcolor}
\usepackage{textcomp}
\usepackage{manyfoot}

\theoremstyle{thmstyleone}
\newtheorem{theorem}{Theorem}
\newtheorem{lemma}[theorem]{Lemma}
\newtheorem{proposition}[theorem]{Proposition}
\newtheorem{corollary}[theorem]{Corollary}
\theoremstyle{thmstyletwo}
\newtheorem{remark}[theorem]{Remark}
\newtheorem{question}[theorem]{Question}

\newcommand{\C}{\mathbb{C}}
\newcommand{\R}{\mathbb{R}}
\newcommand{\Cg}{\operatorname{Cg}}
\newcommand{\cspan}{\overline{\operatorname{span}}}

\begin{document}

\title[Principal Realization of the Finite-Dimensional Congruence]{Principal Realization of the Finite-Dimensional Congruence on Hilbert Sublattices}

\author*[1]{\fnm{Joaquim Reizi} \sur{Higuchi}}\email{joaquim-reizi@alumni.tus.ac.jp}

\affil*[1]{\orgdiv{Graduate School, Program in Natural Sciences}, \orgname{The Open University of Japan}, \orgaddress{\city{Chiba}, \country{Japan}}}

\abstract{Let $H$ be a separable infinite-dimensional complex Hilbert space and let $\theta_H$ be the congruence of the orthomodular lattice $L(H)$ of closed subspaces of $H$ whose zero class consists of the finite-dimensional subspaces. In $L(H)$ this congruence is generated by any single atom. We prove a finitary version of this fact. There are four elements of $L(H)$, namely a closed subspace, the graphs of two isometries and a line $z$, such that on every subalgebra $T$ of $L(H)$ containing them the restriction of $\theta_H$ is the principal congruence of $T$ generated by the pair $(z,0)$. The key point is that a fixed composition of four Sasaki projections acts as a unilateral shift on the lines spanned by an orthonormal basis. Consequently, for every subalgebra $S$ of $L(H)$, the quotient of $S$ by the restriction of $\theta_H$ embeds into the quotient of the subalgebra generated by $S$ and the four elements by the principal congruence of an atom; in particular, finite generation is preserved. Combined with a recently constructed three-generated orthomodular lattice that admits no embedding into any $\sigma$-complete orthomodular lattice, this yields a subalgebra of $L(\ell^2)$ generated by seven elements whose quotient by the principal congruence of an atom admits no such embedding. Hence the class of finitely generated orthomodular lattices that embed into $\sigma$-complete orthomodular lattices is not closed under quotients by principal congruences.}

\keywords{Orthomodular lattice, Lattice of closed subspaces, Principal congruence, Sasaki projection, $\sigma$-complete orthomodular lattice, Completion problem}

\maketitle

\section{Introduction}\label{sec:intro}

The lattice $L(H)$ of closed subspaces of a Hilbert space $H$, with intersection as meet, closed linear span as join and orthogonal complement as orthocomplementation, is the motivating example of an orthomodular lattice \cite{BvN36,Hus37,Kal83,PP91}. Congruences of an orthomodular lattice are determined by their zero classes, and these zero classes are exactly the lattice ideals that are closed under Sasaki projections \cite{Fin66}; see also \cite{BH00,Kal83}. When $H$ is infinite-dimensional, the finite-dimensional subspaces form such an ideal \cite[Theorem~2]{Fin66}. We denote the corresponding congruence of $L(H)$ by $\theta_H$ and call it the \emph{finite-dimensional congruence}. The quotient $L(H)/\theta_H$ may be regarded as a lattice-theoretic counterpart of the Calkin algebra \cite{Cal41}. It is easy to see that $\theta_H$ is principal; in fact $\theta_H=\Cg_{L(H)}(a,0)$ for every atom $a$ of $L(H)$ (Proposition~\ref{prop:Lprincipal}). The proof of this fact, however, uses Sasaki projections onto arbitrary lines of $H$.

In this paper we prove a finitary version of Proposition~\ref{prop:Lprincipal}. Let $H$ be separable. We exhibit four elements of $L(H)$, namely a closed subspace $H_0$, the graphs $G_V$ and $G_W$ of two isometries, and a line $z$, with the following property (Theorem~\ref{thm:main}): \emph{for every subalgebra $T$ of $L(H)$ that contains $H_0$, $G_V$, $G_W$ and $z$, the restriction of $\theta_H$ to $T$ is the principal congruence $\Cg_T(z,0)$}. The key observation (Lemma~\ref{lem:shift}) is that a fixed composition of four Sasaki projections acts as a unilateral shift on the lines spanned by an orthonormal basis of $H$. Hence the principal congruence generated by a single line collapses an increasing sequence of finite-dimensional subspaces with dense union, and one further Sasaki projection reaches every finite-dimensional member of $T$. As a consequence (Corollary~\ref{cor:realization}), for every subalgebra $S$ of $L(H)$ the quotient $S/(\theta_H|_S)$ embeds into $T/\Cg_T(z,0)$, where $T$ is generated by $S$ together with the four elements above; in particular, $T$ is finitely generated whenever $S$ is.

Our motivation comes from the completion problem for orthomodular lattices. Whether every orthomodular lattice can be embedded into a complete orthomodular lattice, and whether it can be embedded into a $\sigma$-complete one, are Problems~1 and~2 in the survey of Harding and Wang \cite{HW22}. It has long been known that the MacNeille completion of an orthomodular lattice need not be orthomodular \cite{Ada69,Har91}; for further work on completions of orthomodular lattices see \cite{BGHR90,BH98,Har93}. For modular ortholattices the analogous question has a negative answer: Herrmann \cite{Her81} constructed a three-generated modular ortholattice which, by results of Kaplansky \cite{Kap55} and of Amemiya and Halperin \cite{AH59}, admits no embedding into a $\sigma$-complete modular ortholattice. In the recent preprint \cite{Hig26}, the author constructed a countable orthomodular lattice, generated by three elements and realized inside a reduced product of finite-dimensional subspace lattices, that admits no embedding into any $\sigma$-complete orthomodular lattice.

Let $\mathcal{E}_\sigma$ denote the class of orthomodular lattices that embed into some $\sigma$-complete orthomodular lattice. This class is closed under subalgebras and direct products, and it contains every subalgebra of every complete orthomodular lattice, in particular every subalgebra of $L(H)$. Since the example of \cite{Hig26} lies in a quotient of a direct product of complete orthomodular lattices, $\mathcal{E}_\sigma$ is not closed under homomorphic images. Combining Proposition~\ref{prop:Lprincipal} with \cite{Hig26}, one even sees that the quotient of the complete orthomodular lattice $L(\ell^2)$ by the principal congruence $\theta_{\ell^2}$ lies outside $\mathcal{E}_\sigma$ (Remark~\ref{rem:calkin}). Theorem~\ref{thm:main} allows us to localize this phenomenon to finitely generated algebras. We show that there are a subalgebra $T$ of $L(\ell^2)$ generated by seven elements and an atom $z$ of $T$ such that $T/\Cg_T(z,0)$ admits no embedding into any $\sigma$-complete orthomodular lattice (Corollary~\ref{cor:seven}); with the specific generators of \cite{Hig26}, five generators suffice (Remark~\ref{rem:five}). Consequently, the class of finitely generated members of $\mathcal{E}_\sigma$ is not closed under quotients by principal congruences, even by congruences generated by a single atom (Corollary~\ref{cor:class}). Finitely generated subalgebras of $L(H)$ also play a central role in recent work on the decidability of quantum logic \cite{Fri21}.

Theorem~\ref{thm:main}, Corollary~\ref{cor:realization} and Proposition~\ref{prop:transfer} do not depend on \cite{Hig26}; only Corollaries~\ref{cor:seven} and~\ref{cor:class} and Remarks~\ref{rem:calkin} and~\ref{rem:five} use the example constructed there.

The paper is organized as follows. Section~\ref{sec:prelim} collects preliminaries on congruences of orthomodular lattices and on Sasaki projections in $L(H)$. Section~\ref{sec:main} contains the main theorem and its consequences for arbitrary subalgebras. In Section~\ref{sec:application} we show that subalgebras of cofinite reduced products of finite-dimensional subspace lattices embed into principal quotients of finitely generated subalgebras of $L(\ell^2)$, and we derive the applications to $\sigma$-complete embeddings. Section~\ref{sec:remarks} contains concluding remarks and a question.

\section{Preliminaries}\label{sec:prelim}

\subsection{Orthomodular Lattices and Their Congruences}

An \emph{ortholattice} is a bounded lattice $(A;\wedge,\vee,0,1)$ with an order-reversing involution $x\mapsto x'$ such that $x\wedge x'=0$ and $x\vee x'=1$. It is \emph{orthomodular} if $x\le y$ implies $y=x\vee(y\wedge x')$ \cite{Kal83}. We regard ortholattices as algebras with the operations $\wedge$, $\vee$, ${}'$, $0$ and $1$. Accordingly, subalgebras, homomorphisms and congruences are taken with respect to these operations, and an \emph{embedding} is an injective homomorphism; it need not preserve infinite joins that happen to exist in its domain. An orthomodular lattice is \emph{$\sigma$-complete} if every countable subset has a join.

We use the following standard facts and notation from universal algebra \cite{BS81}. If $\theta$ is a congruence of an algebra $A$ and $B$ is a subalgebra of $A$, then $\theta|_B=\theta\cap(B\times B)$ is a congruence of $B$. For $a,b\in A$, $\Cg_A(a,b)$ denotes the least congruence of $A$ containing $(a,b)$. A \emph{unary polynomial} of $A$ is a map $A\to A$ of the form $x\mapsto t(x,c_1,\dots,c_k)$, where $t$ is a term and $c_1,\dots,c_k\in A$; if $a\mathrel{\theta}b$, then $p(a)\mathrel{\theta}p(b)$ for every unary polynomial $p$ of $A$. If $A$ is a lattice and $\theta$ is a congruence of $A$, then the zero class $0/\theta$ is an ideal of $A$: if $a,b\in0/\theta$, then $a\vee b\mathrel{\theta}0\vee0=0$, and if $c\le a\in0/\theta$, then $c=c\wedge a\mathrel{\theta}c\wedge0=0$.

Let $A$ be an orthomodular lattice. For $y\in A$, the \emph{Sasaki projection} onto $y$ is the unary polynomial
\[
\pi_y(x)=y\wedge(y'\vee x)
\]
\cite{Sas54}; see also \cite{GGN17,Kal83}. Note that $\pi_y(0)=y\wedge y'=0$. For $x,y\in A$ we put
\[
\delta(x,y)=(x\vee y)\wedge(x\wedge y)'.
\]

\begin{lemma}\label{lem:delta}
Let $A$ be an orthomodular lattice and let $x,y\in A$.
\begin{enumerate}
\item[(i)] $x\vee y=(x\wedge y)\vee\delta(x,y)$; in particular, $\delta(x,y)=0$ if and only if $x=y$.
\item[(ii)] For every congruence $\theta$ of $A$, we have $x\mathrel{\theta}y$ if and only if $\delta(x,y)\mathrel{\theta}0$.
\end{enumerate}
Consequently, two congruences of $A$ with the same zero class are equal.
\end{lemma}

\begin{proof}
(i) Since $x\wedge y\le x\vee y$, the orthomodular law gives $x\vee y=(x\wedge y)\vee\delta(x,y)$. If $\delta(x,y)=0$, then $x\vee y=x\wedge y$, and hence $x=y$. Conversely, $\delta(x,x)=x\wedge x'=0$.

(ii) If $x\mathrel{\theta}y$, then $\delta(x,y)\mathrel{\theta}\delta(x,x)=0$. Conversely, if $\delta(x,y)\mathrel{\theta}0$, then (i) gives $x\vee y\mathrel{\theta}(x\wedge y)\vee0=x\wedge y$. Therefore $x=x\wedge(x\vee y)\mathrel{\theta}x\wedge(x\wedge y)=x\wedge y$, and similarly $y\mathrel{\theta}x\wedge y$; thus $x\mathrel{\theta}y$.
\end{proof}

Lemma~\ref{lem:delta} is classical; it underlies the correspondence between congruences and ideals closed under Sasaki projections \cite{Fin66,Kal83}.

\subsection{Subspace Lattices}

Let $H$ be a complex Hilbert space. The set $L(H)$ of closed linear subspaces of $H$ is a complete orthomodular lattice with $X\wedge Y=X\cap Y$, $X\vee Y=\overline{X+Y}$ and $X'=X^\perp$ \cite{BvN36,Hus37,Kal83}. We refer to subalgebras of $L(H)$ as \emph{Hilbert sublattices}. For $Y\in L(H)$ we write $P_Y$ for the orthogonal projection of $H$ onto $Y$. The atoms of $L(H)$ are the lines $\C v$ with $v\neq0$, and the join of finitely many finite-dimensional subspaces is their sum.

\begin{lemma}\label{lem:sasaki}
Let $X,Y\in L(H)$. Then $\pi_Y(X)=\overline{P_YX}$. In particular, $\pi_Y(X)=P_YX$ if $X$ is finite-dimensional, and $\pi_Y(\C v)=\C P_Yv$ for every $v\in H$.
\end{lemma}

\begin{proof}
Here $\pi_Y(X)=Y\cap\overline{Y^\perp+X}$. For $x\in X$ we have $P_Yx\in Y$ and $P_Yx=(P_Yx-x)+x\in Y^\perp+X$; hence $\overline{P_YX}\subseteq\pi_Y(X)$. Conversely, let $y\in\pi_Y(X)$ and choose $u_n\in Y^\perp$ and $x_n\in X$ with $u_n+x_n\to y$. Then $y=P_Yy=\lim_nP_Y(u_n+x_n)=\lim_nP_Yx_n$, so $y\in\overline{P_YX}$. If $X$ is finite-dimensional, then so is $P_YX$, which is therefore closed.
\end{proof}

\begin{proposition}[Finch]\label{prop:finch}
Let $H$ be infinite-dimensional. There is a unique congruence $\theta_H$ of $L(H)$ whose zero class is the set of finite-dimensional subspaces of $H$. For $X,Y\in L(H)$, we have $X\mathrel{\theta_H}Y$ if and only if $\delta(X,Y)=(X\vee Y)\cap(X\cap Y)^\perp$ is finite-dimensional.
\end{proposition}

\begin{proof}
The finite-dimensional subspaces form an ideal of $L(H)$, and by Lemma~\ref{lem:sasaki} this ideal is closed under all Sasaki projections. By \cite[Theorem~1]{Fin66}, such an ideal is the zero class of a congruence; for the ideal at hand this is \cite[Theorem~2]{Fin66}. Uniqueness and the description of $\theta_H$ follow from Lemma~\ref{lem:delta}.
\end{proof}

\begin{proposition}\label{prop:Lprincipal}
Let $H$ be infinite-dimensional and let $a$ be an atom of $L(H)$. Then $\theta_H=\Cg_{L(H)}(a,0)$.
\end{proposition}

\begin{proof}
Write $a=\C v$ and $\gamma=\Cg_{L(H)}(a,0)$, and let $w\in H$ be nonzero. If $\langle v,w\rangle\neq0$, then $P_{\C w}v\neq0$, so $\pi_{\C w}(a)=\C w$ by Lemma~\ref{lem:sasaki}; since $\pi_{\C w}(0)=0$, it follows that $\C w\mathrel{\gamma}0$. If $\langle v,w\rangle=0$, put $u=v+w$. Then $\langle v,u\rangle\neq0$ and $\langle u,w\rangle\neq0$, so $\C u\mathrel{\gamma}0$ by the first case, and $\C w=\pi_{\C w}(\C u)\mathrel{\gamma}\pi_{\C w}(0)=0$. Thus every line, and hence every finite-dimensional subspace, lies in $0/\gamma$. On the other hand, $\gamma\subseteq\theta_H$ because $a$ is finite-dimensional. Hence $\gamma$ and $\theta_H$ have the same zero class, and $\gamma=\theta_H$ by Lemma~\ref{lem:delta}.
\end{proof}

\section{Principal Realization}\label{sec:main}

Throughout this section, $H$ is a separable infinite-dimensional complex Hilbert space and $(e_n)_{n\ge0}$ is a fixed orthonormal basis of $H$. Let
\[
H_0=\cspan\{e_{2n}:n\ge0\},\qquad H_1=\cspan\{e_{2n+1}:n\ge0\}=H_0^\perp,
\]
and let $U\colon H_0\to H_0$ and $V,W\colon H_0\to H_1$ be the bounded linear operators determined by
\[
Ue_{2n}=e_{2n+2},\qquad Ve_{2n}=e_{2n+1},\qquad We_{2n}=e_{2n+3}\qquad(n\ge0).
\]
Thus $U$ is a unilateral shift, $V$ is a unitary operator from $H_0$ onto $H_1$, and $W=VU$ is an isometry. For an isometry $R\colon H_0\to H_1$ we put
\[
G_R=\{x+Rx:x\in H_0\}.
\]
This is a closed subspace of $H$: if $x_k+Rx_k\to h$, then $x_k=P_{H_0}(x_k+Rx_k)\to P_{H_0}h$, and hence $h=P_{H_0}h+RP_{H_0}h\in G_R$. Finally, let $z=\C e_0$.

\begin{lemma}\label{lem:graph}
Let $R\colon H_0\to H_1$ be an isometry.
\begin{enumerate}
\item[(i)] For every $x\in H_0$ we have $P_{G_R}x=\frac12(x+Rx)$.
\item[(ii)] If $R$ maps $H_0$ onto $H_1$, then $P_{G_R}y=\frac12(R^*y+y)$ for every $y\in H_1$.
\end{enumerate}
\end{lemma}

\begin{proof}
Every element of $G_R$ has the form $w+Rw$ with $w\in H_0$. Recall that $H_0\perp H_1$.

(i) Let $x\in H_0$. Since $R$ is isometric,
\[
\langle x-Rx,\,w+Rw\rangle=\langle x,w\rangle-\langle Rx,Rw\rangle=0\qquad(w\in H_0).
\]
As $\frac12(x+Rx)\in G_R$ and $x-\frac12(x+Rx)=\frac12(x-Rx)$, this proves~(i).

(ii) Let $y\in H_1$. Then
\[
\langle y-R^*y,\,w+Rw\rangle=\langle y,Rw\rangle-\langle R^*y,w\rangle=0\qquad(w\in H_0),
\]
and $\frac12(R^*y+y)=\frac12(R^*y+RR^*y)\in G_R$, because $RR^*$ is the identity of $H_1$.
\end{proof}

\begin{lemma}\label{lem:shift}
Consider the unary polynomials of $L(H)$
\[
\sigma=\pi_{H_0}\circ\pi_{G_V}\circ\pi_{H_1}\circ\pi_{G_W},\qquad\tau=\pi_{H_1}\circ\pi_{G_V}.
\]
For every nonzero $x\in H_0$ we have $\sigma(\C x)=\C Ux$ and $\tau(\C x)=\C Vx$. In particular,
\[
\sigma^n(z)=\C e_{2n}\quad\text{and}\quad\tau(\sigma^n(z))=\C e_{2n+1}\qquad(n\ge0).
\]
\end{lemma}

\begin{proof}
By Lemma~\ref{lem:sasaki}, $\pi_Y(\C v)=\C P_Yv$ for all $Y\in L(H)$ and $v\in H$. Let $x\in H_0$ be nonzero. By Lemma~\ref{lem:graph}(i), $\pi_{G_W}(\C x)=\C(x+Wx)$. Next, $P_{H_1}(x+Wx)=Wx$, so $\pi_{H_1}(\C(x+Wx))=\C Wx$. Applying Lemma~\ref{lem:graph}(ii) to $R=V$ and $y=Wx=VUx$, and using that $V^*V$ is the identity of $H_0$, we obtain $P_{G_V}(Wx)=\frac12(Ux+VUx)$; hence $\pi_{G_V}(\C Wx)=\C(Ux+VUx)$. Finally, $P_{H_0}(Ux+VUx)=Ux$, so $\sigma(\C x)=\C Ux$. Similarly, $\pi_{G_V}(\C x)=\C(x+Vx)$ by Lemma~\ref{lem:graph}(i), and therefore $\tau(\C x)=\C P_{H_1}(x+Vx)=\C Vx$. All vectors occurring here are nonzero because $U$, $V$ and $W$ are isometries. The last assertion follows from $U^ne_0=e_{2n}$ and $Ve_{2n}=e_{2n+1}$.
\end{proof}

\begin{theorem}\label{thm:main}
Let $T$ be a subalgebra of $L(H)$ containing $H_0$, $G_V$, $G_W$ and $z$. Then
\[
\theta_H|_T=\Cg_T(z,0).
\]
In other words, the finite-dimensional members of $T$ form the zero class of the principal congruence of $T$ generated by the atom $z$.
\end{theorem}

\begin{proof}
Put $\gamma=\Cg_T(z,0)$. Since $H_0$, $H_1=H_0^\perp$, $G_V$ and $G_W$ belong to $T$, the maps $\sigma$ and $\tau$ of Lemma~\ref{lem:shift}, as well as the Sasaki projections $\pi_D$ with $D\in T$, restrict to unary polynomials of $T$; all of them send $0$ to $0$.

\emph{Step~1.} By Lemma~\ref{lem:shift}, for every $n\ge0$ the lines $\C e_{2n}=\sigma^n(z)$ and $\C e_{2n+1}=\tau(\sigma^n(z))$ belong to $T$. Since $z\mathrel{\gamma}0$, we obtain $\C e_k\mathrel{\gamma}0$ for all $k\ge0$.

\emph{Step~2.} For $k\ge1$ let $F_k=\C e_0\vee\dots\vee\C e_{k-1}=\operatorname{span}\{e_0,\dots,e_{k-1}\}$. Then $F_k\in T$, and $F_k\mathrel{\gamma}0$ because $0/\gamma$ is an ideal of $T$.

\emph{Step~3.} Let $D\in T$ be finite-dimensional. The subspaces $P_DF_k$ $(k\ge1)$ form an increasing chain in the finite-dimensional space $D$, so there is $k_0$ such that $P_DF_k=P_DF_{k_0}$ for all $k\ge k_0$. Since $\bigcup_kF_k$ is dense in $H$ and $P_D$ is continuous with $P_D(H)=D$, the subspace $\bigcup_kP_DF_k=P_DF_{k_0}$ is dense in $D$; being finite-dimensional, it equals $D$. By Lemma~\ref{lem:sasaki}, $\pi_D(F_{k_0})=P_DF_{k_0}=D$, and therefore $D=\pi_D(F_{k_0})\mathrel{\gamma}\pi_D(0)=0$.

\emph{Step~4.} The restriction $\theta_H|_T$ is a congruence of $T$, and $z\mathrel{\theta_H}0$. Hence $\gamma\subseteq\theta_H|_T$, so every element of $0/\gamma$ is finite-dimensional.

By Steps~3 and~4, $0/\gamma$ is exactly the set of finite-dimensional members of $T$, which is the zero class of $\theta_H|_T$. Thus $\gamma=\theta_H|_T$ by Lemma~\ref{lem:delta}.
\end{proof}

\begin{corollary}\label{cor:realization}
Let $S$ be a subalgebra of $L(H)$, and let $T$ be the subalgebra of $L(H)$ generated by $S\cup\{H_0,G_V,G_W,z\}$. Then
\[
\theta_H|_S=\Cg_T(z,0)|_S,
\]
and $X/(\theta_H|_S)\mapsto X/\Cg_T(z,0)$ is an embedding of $S/(\theta_H|_S)$ into $T/\Cg_T(z,0)$. If $S$ is generated by $m$ elements, then $T$ is generated by $m+4$ elements and $T/\Cg_T(z,0)$ is generated by $m+3$ elements. If $S$ is countable, then so is $T$.
\end{corollary}

\begin{proof}
By Theorem~\ref{thm:main}, $\theta_H|_S=(\theta_H|_T)|_S=\Cg_T(z,0)|_S$. Hence the map in question is well defined and injective; it is a homomorphism because it is induced by the inclusion $S\subseteq T$. If $S$ is generated by $X_1,\dots,X_m$, then $T$ is generated by $X_1,\dots,X_m,H_0,G_V,G_W,z$, and since $z/\Cg_T(z,0)=0/\Cg_T(z,0)$, the quotient $T/\Cg_T(z,0)$ is generated by the classes of $X_1,\dots,X_m,H_0,G_V,G_W$. Finally, a subalgebra generated by a countable set is countable.
\end{proof}

\begin{remark}[Diagonal form]\label{rem:diagonal}
The four elements take a particularly transparent form when $H$ is the direct sum of two copies of a Hilbert space. Let $K$ be a separable infinite-dimensional Hilbert space with orthonormal basis $(f_n)_{n\ge0}$, let $U_K$ be the unilateral shift $f_n\mapsto f_{n+1}$, and apply the construction above to $H=K\oplus K$ with $e_{2n}=(f_n,0)$ and $e_{2n+1}=(0,f_n)$. Then $H_0=K\oplus0$, $G_V=\{(h,h):h\in K\}$ is the graph of the identity, $G_W=\{(h,U_Kh):h\in K\}$ is the graph of $U_K$, and $z=\C(f_0,0)$. The diagonal map $\iota\colon L(K)\to L(K\oplus K)$, $\iota(X)=X\oplus X$, is an embedding, since all operations are computed coordinatewise, and $\delta(\iota(X),\iota(Y))=\iota(\delta(X,Y))$. Hence $X\mathrel{\theta_K}Y$ if and only if $\iota(X)\mathrel{\theta_{K\oplus K}}\iota(Y)$, and Corollary~\ref{cor:realization} applied to $\iota(S)$ yields, for every subalgebra $S$ of $L(K)$,
\[
(\iota\times\iota)^{-1}\bigl(\Cg_T(z,0)\bigr)=\theta_K|_S,
\]
where $T$ is generated by $\iota(S)$, the coordinate subspace $K\oplus0$, the graphs of the identity and of $U_K$, and the line $\C(f_0,0)$.
\end{remark}

\begin{remark}\label{rem:variants}
(i) If $S$ is countable, Corollary~\ref{cor:realization} can also be proved without the Sasaki projections $\pi_D$ used in Step~3. Indeed, list the finite-dimensional members of $S$ as $D_1,D_2,\dots$ (with repetitions if there are only finitely many), and obtain the orthonormal basis $(e_n)$ by successively extending orthonormal bases of $D_1+\dots+D_j$ $(j\ge1)$ and then adjoining an orthonormal basis of the orthogonal complement of the closed span of their union. Every $D_j$ is then contained in some $F_k$, and $D_j\mathrel{\gamma}0$ follows from Step~2 because $0/\gamma$ is an ideal. The argument via $\pi_D$ removes the countability assumption and yields Theorem~\ref{thm:main} for all of $T$.

(ii) The proofs in Sections~\ref{sec:prelim} and~\ref{sec:main} use only orthogonal projections and isometries. Hence Proposition~\ref{prop:Lprincipal}, Theorem~\ref{thm:main} and Corollary~\ref{cor:realization} hold verbatim for real separable Hilbert spaces.
\end{remark}

\section{Principal Quotients Without \texorpdfstring{$\sigma$}{sigma}-Complete Embeddings}\label{sec:application}

Throughout this section, $\ell^2$ denotes the complex Hilbert space $\ell^2(\mathbb{N};\C)$. For orthomodular lattices $A_N$ $(N\ge1)$, let $\Phi$ be the congruence of $\prod_{N\ge1}A_N$ defined by $x\mathrel{\Phi}y$ if and only if $x_N=y_N$ for all but finitely many $N$. The quotient $\prod_NA_N/\Phi$ is an orthomodular lattice, which we call the \emph{cofinite reduced product} of the $A_N$; in \cite{Hig26} it is described as the quotient by eventual equality.

\begin{lemma}\label{lem:block}
Let $(E_N)_{N\ge1}$ be nonzero finite-dimensional complex Hilbert spaces and let $K=\bigoplus_{N\ge1}E_N$ be their Hilbert direct sum. For $x=(x_N)_N\in\prod_NL(E_N)$ put
\[
\beta(x)=\bigoplus_Nx_N=\{(v_N)_N\in K:v_N\in x_N\text{ for all }N\}.
\]
Then $\beta\colon\prod_NL(E_N)\to L(K)$ is an embedding, and for all $x,y\in\prod_NL(E_N)$ we have $\beta(x)\mathrel{\theta_K}\beta(y)$ if and only if $x\mathrel{\Phi}y$. Consequently, $\beta$ induces an embedding of $\prod_NL(E_N)/\Phi$ into $L(K)/\theta_K$.
\end{lemma}

\begin{proof}
Each $\beta(x)$ is closed, being an intersection of preimages of closed sets under the continuous coordinate maps. Clearly $\beta$ preserves meets, $\beta(0)=0$ and $\beta(1)=K$. Identifying $E_N$ with the $N$th summand of $K$, we have $\beta(x)\cap E_N=x_N$, so $\beta$ is injective. A vector $v\in K$ is orthogonal to $\beta(x)$ if and only if $v_N\perp x_N$ for every $N$, as one sees by testing against vectors supported in a single summand. Hence $\beta(x)^\perp=\beta(x')$, where $x'=(x_N^\perp)_N$, and joins are preserved by the De~Morgan law $X\vee Y=(X^\perp\wedge Y^\perp)^\perp$. Thus $\beta$ is an embedding, and
\[
\delta(\beta(x),\beta(y))=\beta(\delta(x,y))=\bigoplus_N\delta(x_N,y_N).
\]
The summands are mutually orthogonal and finite-dimensional, so this subspace is finite-dimensional if and only if $\delta(x_N,y_N)\neq0$ for only finitely many $N$, that is, by Lemma~\ref{lem:delta}, if and only if $x\mathrel{\Phi}y$. The claim now follows from Proposition~\ref{prop:finch}.
\end{proof}

\begin{lemma}\label{lem:complex}
Let $E$ be a finite-dimensional real inner product space and let $E_\C=E\oplus iE$ be its complexification, with the Hermitian inner product extending that of $E$. Then $c(X)=X+iX$ defines an embedding $c\colon L(E)\to L(E_\C)$.
\end{lemma}

\begin{proof}
Every element of $E_\C$ can be written uniquely as $u+iv$ with $u,v\in E$, and $u+iv\in c(X)$ if and only if $u,v\in X$. Hence $c$ is injective and preserves meets; clearly $c(0)=0$ and $c(E)=E_\C$. Since $X$ spans $c(X)$ over $\C$, the space $c(X)^\perp$ consists of the vectors orthogonal to $X$. For $u,v\in E$ and $x\in X$, the real and imaginary parts of $\langle u+iv,x\rangle$ are $\langle u,x\rangle$ and $\pm\langle v,x\rangle$. Hence $c(X)^\perp=c(X^\perp)$, and joins are preserved by the De~Morgan law.
\end{proof}

\begin{proposition}\label{prop:transfer}
Let $(E_N)_{N\ge1}$ be nonzero finite-dimensional real inner product spaces, let $M=\prod_NL(E_N)/\Phi$, and let $A$ be a subalgebra of $M$ generated by $m$ elements. Then there are a subalgebra $T$ of $L(\ell^2)$ generated by $m+4$ elements and an atom $z$ of $T$ such that $A$ embeds into $T/\Cg_T(z,0)$, and $T/\Cg_T(z,0)$ is generated by $m+3$ elements.
\end{proposition}

\begin{proof}
Choose $a^{(1)},\dots,a^{(m)}\in\prod_NL(E_N)$ whose classes modulo $\Phi$ generate $A$. Let $K=\bigoplus_N(E_N)_\C$, a separable infinite-dimensional complex Hilbert space, and let $\varepsilon\colon\prod_NL(E_N)\to L(K)$ be the composite of the coordinatewise complexification $\prod_Nc_N\colon\prod_NL(E_N)\to\prod_NL((E_N)_\C)$ of Lemma~\ref{lem:complex} with the embedding $\beta$ of Lemma~\ref{lem:block}. Then $\varepsilon$ is an embedding. Let $B$ be the subalgebra of $\prod_NL(E_N)$ generated by $a^{(1)},\dots,a^{(m)}$ and put $S=\varepsilon(B)$; thus $S$ is the subalgebra of $L(K)$ generated by $\varepsilon(a^{(1)}),\dots,\varepsilon(a^{(m)})$. For $x,y\in B$, Lemma~\ref{lem:block} and the injectivity of the maps $c_N$ give
\[
\varepsilon(x)\mathrel{\theta_K}\varepsilon(y)\iff(c_N(x_N))_N\mathrel{\Phi}(c_N(y_N))_N\iff x\mathrel{\Phi}y.
\]
Hence $\varepsilon(x)/\theta_K\mapsto x/\Phi$ is an isomorphism of $S/(\theta_K|_S)$ onto the image of $B$ in $M$, which is $A$. By Corollary~\ref{cor:realization} applied to $K$ and $S$, there are a subalgebra $T_0$ of $L(K)$ generated by $m+4$ elements and an atom $z_0\in T_0$ such that $S/(\theta_K|_S)$, and hence $A$, embeds into $T_0/\Cg_{T_0}(z_0,0)$, which is generated by $m+3$ elements. Finally, a unitary operator $\Omega\colon K\to\ell^2$ induces an isomorphism $L(K)\to L(\ell^2)$, $X\mapsto\Omega X$, which maps atoms to atoms; put $T=\Omega T_0$ and $z=\Omega z_0$.
\end{proof}

\begin{corollary}\label{cor:seven}
There are a subalgebra $T$ of $L(\ell^2)$ generated by seven elements and an atom $z$ of $T$ such that $T/\Cg_T(z,0)$ admits no embedding into any $\sigma$-complete orthomodular lattice. Moreover, $T/\Cg_T(z,0)$ is generated by six elements.
\end{corollary}

\begin{proof}
By \cite[Theorem~1.1 and Sections~5--6]{Hig26}, there is a subalgebra $A$ of the cofinite reduced product $\prod_{N\ge1}L(\R^N\oplus\R^N)/\Phi$, generated by three elements, that admits no embedding into any $\sigma$-complete orthomodular lattice. Proposition~\ref{prop:transfer} with $E_N=\R^N\oplus\R^N$ and $m=3$ provides $T$ and $z$ such that $A$ embeds into $T/\Cg_T(z,0)$, and $T/\Cg_T(z,0)$ is generated by six elements. If $T/\Cg_T(z,0)$ embedded into a $\sigma$-complete orthomodular lattice $C$, then by composition so would $A$, contrary to the choice of $A$.
\end{proof}

\begin{corollary}\label{cor:class}
Let $\mathcal{E}_\sigma$ be the class of orthomodular lattices that embed into some $\sigma$-complete orthomodular lattice. Then $\mathcal{E}_\sigma$ is closed under subalgebras and direct products and contains every subalgebra of $L(\ell^2)$, but the class of finitely generated members of $\mathcal{E}_\sigma$ is not closed under quotients by principal congruences generated by atoms. The same holds with ``complete'' in place of ``$\sigma$-complete''.
\end{corollary}

\begin{proof}
If $A_i$ embeds into a $\sigma$-complete orthomodular lattice $C_i$ for each $i$, then $\prod_iA_i$ embeds into $\prod_iC_i$, which is $\sigma$-complete because joins in a product are computed coordinatewise; closure under subalgebras is clear. Every subalgebra of the complete orthomodular lattice $L(\ell^2)$ belongs to $\mathcal{E}_\sigma$. The algebra $T$ of Corollary~\ref{cor:seven} is therefore a finitely generated member of $\mathcal{E}_\sigma$, while its quotient $T/\Cg_T(z,0)$ by the principal congruence generated by the atom $z$ is a finitely generated orthomodular lattice outside $\mathcal{E}_\sigma$. Since complete orthomodular lattices are $\sigma$-complete, the same algebras witness the last assertion.
\end{proof}

\begin{remark}\label{rem:calkin}
By Proposition~\ref{prop:Lprincipal}, $\theta_{\ell^2}=\Cg_{L(\ell^2)}(a,0)$ for every atom $a$ of $L(\ell^2)$. The proof of Proposition~\ref{prop:transfer} shows that the algebra $A$ in the proof of Corollary~\ref{cor:seven} embeds into $L(K)/\theta_K\cong L(\ell^2)/\theta_{\ell^2}$. Hence the quotient of the complete orthomodular lattice $L(\ell^2)$ by the principal congruence $\Cg_{L(\ell^2)}(a,0)$ admits no embedding into any $\sigma$-complete orthomodular lattice. Corollary~\ref{cor:seven} shows that this phenomenon already occurs within finitely generated subalgebras of $L(\ell^2)$.
\end{remark}

\begin{remark}\label{rem:five}
The number of generators in Corollary~\ref{cor:seven} can be reduced by using the particular generators of \cite{Hig26}. There, $A$ is generated by the classes of
\[
p=(\R^N\oplus0)_N,\qquad q=(\operatorname{graph}T_N)_N,\qquad r=(\operatorname{graph}\mathrm{id}_{\R^N})_N,
\]
where $T_N$ is the truncated shift on $\R^N$ \cite[Section~5]{Hig26}. Put $K_1=\bigoplus_N\C^N$ and identify $K=\bigoplus_N(\C^N\oplus\C^N)$ with $K_1\oplus K_1$. Then $\varepsilon(p)=K_1\oplus0$ and $\varepsilon(r)$ is the graph of the identity of $K_1$. Choose an orthonormal basis $(f_n)$ of $K_1$ and use the orthonormal basis $e_{2n}=(f_n,0)$, $e_{2n+1}=(0,f_n)$ of $K$, as in Remark~\ref{rem:diagonal}. Then $H_0=\varepsilon(p)$ and $G_V=\varepsilon(r)$, so the subalgebra $T$ of Corollary~\ref{cor:realization} is generated by the five elements $\varepsilon(p)$, $\varepsilon(q)$, $\varepsilon(r)$, $G_W$ and $z$, where $G_W$ is the graph of the unilateral shift of $K_1$ with respect to $(f_n)$. Consequently, the algebra $T$ in Corollary~\ref{cor:seven} can be chosen to be generated by five elements, and then $T/\Cg_T(z,0)$ is generated by four elements.
\end{remark}

\section{Concluding Remarks}\label{sec:remarks}

Theorem~\ref{thm:main} shows that, in a separable Hilbert space, the finite-dimensional congruence becomes principal on every Hilbert sublattice containing four fixed elements, and Proposition~\ref{prop:transfer} transfers this to subalgebras of cofinite reduced products of finite-dimensional subspace lattices. Every countable orthomodular lattice is a subalgebra of a three-generated one \cite{Har02}, but it is not clear whether such a reduction of the number of generators is possible within principal quotients of Hilbert sublattices. We therefore ask the following.

\begin{question}\label{q:generators}
What is the least number $g$ such that there are a subalgebra $T$ of $L(\ell^2)$ generated by $g$ elements and an atom $z$ of $T$ for which $T/\Cg_T(z,0)$ admits no embedding into any $\sigma$-complete orthomodular lattice?
\end{question}

By Remark~\ref{rem:five} we have $g\le5$. On the other hand, every orthomodular lattice generated by two elements is finite \cite{BH00,Kal83}, hence complete, so $g\ge3$. It would also be interesting to know whether the four elements in Theorem~\ref{thm:main} can be replaced by fewer elements.

%% Acknowledgements can be added here, e.g.
%% \bmhead{Acknowledgements}
%% The author thanks ...

\section*{Statements and Declarations}

\bmhead{Funding}
No funding was received for conducting this study.

\bmhead{Competing interests}
The author has no competing interests to declare that are relevant to the content of this article.

\bmhead{Ethics approval and consent to participate}
Not applicable.

\bmhead{Consent for publication}
Not applicable.

\bmhead{Data availability}
Data sharing is not applicable to this article as no datasets were generated or analysed during the current study.

\bmhead{Materials availability}
Not applicable.

\bmhead{Code availability}
Not applicable.

\bmhead{Author contributions}
The author is the sole contributor to this work.

\bmhead{Use of generative AI}
During the preparation of this manuscript the author used Claude (Anthropic) for literature search and for drafting and editing the exposition. The author reviewed and edited the content, checked all mathematical arguments and references, and takes full responsibility for the content of the publication.


\begin{thebibliography}{22}

\bibitem{Ada69}
Adams, D.H.: The completion by cuts of an orthocomplemented modular lattice. Bull. Austral. Math. Soc. \textbf{1}, 279--280 (1969). \url{https://doi.org/10.1017/S0004972700041526}

\bibitem{AH59}
Amemiya, I., Halperin, I.: Complemented modular lattices. Canad. J. Math. \textbf{11}, 481--520 (1959). \url{https://doi.org/10.4153/CJM-1959-047-6}

\bibitem{BvN36}
Birkhoff, G., von Neumann, J.: The logic of quantum mechanics. Ann. of Math. (2) \textbf{37}(4), 823--843 (1936). \url{https://doi.org/10.2307/1968621}

\bibitem{BGHR90}
Bruns, G., Greechie, R., Harding, J., Roddy, M.: Completions of orthomodular lattices. Order \textbf{7}(1), 67--76 (1990)

\bibitem{BH98}
Bruns, G., Harding, J.: Amalgamation of ortholattices. Order \textbf{14}(3), 193--209 (1997/98). \url{https://doi.org/10.1023/A:1006090004568}

\bibitem{BH00}
Bruns, G., Harding, J.: Algebraic aspects of orthomodular lattices. In: Coecke, B., Moore, D., Wilce, A. (eds.) Current Research in Operational Quantum Logic. Fundamental Theories of Physics, vol.~111, pp.~37--65. Kluwer, Dordrecht (2000). \url{https://doi.org/10.1007/978-94-017-1201-9_2}

\bibitem{BS81}
Burris, S., Sankappanavar, H.P.: A Course in Universal Algebra. Graduate Texts in Mathematics, vol.~78. Springer, New York (1981). \url{https://doi.org/10.1007/978-1-4613-8130-3}

\bibitem{Cal41}
Calkin, J.W.: Two-sided ideals and congruences in the ring of bounded operators in Hilbert space. Ann. of Math. (2) \textbf{42}, 839--873 (1941). \url{https://doi.org/10.2307/1968771}

\bibitem{Fin66}
Finch, P.D.: Congruence relations on orthomodular lattices. J. Austral. Math. Soc. \textbf{6}(1), 46--54 (1966). \url{https://doi.org/10.1017/S1446788700003992}

\bibitem{Fri21}
Fritz, T.: Quantum logic is undecidable. Arch. Math. Logic \textbf{60}(3--4), 329--341 (2021). \url{https://doi.org/10.1007/s00153-020-00749-0}

\bibitem{GGN17}
Gabri\"els, J.J.M., Gagola, S.M., III, Navara, M.: Sasaki projections. Algebra Universalis \textbf{77}(3), 305--320 (2017). \url{https://doi.org/10.1007/s00012-017-0428-1}

\bibitem{Har91}
Harding, J.: Orthomodular lattices whose MacNeille completions are not orthomodular. Order \textbf{8}(1), 93--103 (1991)

\bibitem{Har93}
Harding, J.: Completions of orthomodular lattices II. Order \textbf{10}(3), 283--294 (1993)

\bibitem{Har02}
Harding, J.: The free orthomodular lattice on countably many generators is a subalgebra of the free orthomodular lattice on three generators. Algebra Universalis \textbf{48}(2), 171--182 (2002). \url{https://doi.org/10.1007/PL00012448}

\bibitem{HW22}
Harding, J., Wang, Z.: Logical aspects of quantum structures. In: Thach, N.N., Kreinovich, V., Ha, D.T., Trung, N.D. (eds.) Financial Econometrics: Bayesian Analysis, Quantum Uncertainty, and Related Topics. Studies in Systems, Decision and Control, vol.~427, pp.~85--104. Springer, Cham (2022). \url{https://doi.org/10.1007/978-3-030-98689-6_6}

\bibitem{Her81}
Herrmann, C.: A finitely generated modular ortholattice. Canad. Math. Bull. \textbf{24}(2), 241--243 (1981). \url{https://doi.org/10.4153/CMB-1981-038-9}

\bibitem{Hig26}
Higuchi, J.R.: A countable three-generated orthomodular lattice with no $\sigma$-complete embedding. Preprint at \url{https://arxiv.org/abs/2610.14859} (2026)

\bibitem{Hus37}
Husimi, K.: Studies on the foundation of quantum mechanics.~I. Proc. Phys.-Math. Soc. Japan (3) \textbf{19}, 766--789 (1937)

\bibitem{Kal83}
Kalmbach, G.: Orthomodular Lattices. London Mathematical Society Monographs, vol.~18. Academic Press, London (1983)

\bibitem{Kap55}
Kaplansky, I.: Any orthocomplemented complete modular lattice is a continuous geometry. Ann. of Math. (2) \textbf{61}(3), 524--541 (1955). \url{https://doi.org/10.2307/1969811}

\bibitem{PP91}
Pt\'ak, P., Pulmannov\'a, S.: Orthomodular Structures as Quantum Logics. Kluwer, Dordrecht (1991)

\bibitem{Sas54}
Sasaki, U.: Orthocomplemented lattices satisfying the exchange axiom. J. Sci. Hiroshima Univ. Ser. A \textbf{17}(3), 293--302 (1954). \url{https://doi.org/10.32917/hmj/1557281141}

\end{thebibliography}
\end{document}